\documentclass[10pt,reqno]{amsart}
\usepackage[letterpaper,margin=1.04in]{geometry}
\usepackage[T1]{fontenc}
\usepackage{lmodern,amsmath,amssymb}
\usepackage{hyperref}
\newcommand{\Var}{\operatorname{Var}}
\newcommand{\C}{\mathbb C}
\newtheorem*{mainthm}{Theorem}
\newtheorem*{familycor}{Corollary}
\theoremstyle{remark}
\newtheorem*{dimremark}{Remark}
\hypersetup{hidelinks,pdftitle={A counterexample to Hertling's variance conjecture},
 pdfauthor={Enrique Becerra, Ludmil Katzarkov, and Ernesto Lupercio}}

\title[Hertling's variance conjecture]{A counterexample to Hertling's variance conjecture}
\author{Enrique Becerra}
\address[Enrique Becerra]{Departamento de Matem\'aticas, Cinvestav-IPN, Av. Instituto Polit\'ecnico Nacional 2508, San Pedro Zacatenco, 07360 Ciudad de M\'exico, Mexico}
\email{ebecerra@math.cinvestav.mx}
\author{Ludmil Katzarkov}
\address[Ludmil Katzarkov]{Simons Center for Geometry and Physics, Stony Brook University, Stony Brook, NY 11794, USA\newline International Center for Mathematical Sciences--Sofia, Institute of Mathematics and Informatics, Bulgarian Academy of Sciences, Acad. G. Bonchev St., Block 8, 1113 Sofia, Bulgaria}
\email{Ludmil.Katzarkov@stonybrook.edu}
\author{Ernesto Lupercio}
\address[Ernesto Lupercio]{Departamento de Matem\'aticas, Cinvestav-IPN, Av. Instituto Polit\'ecnico Nacional 2508, San Pedro Zacatenco, 07360 Ciudad de M\'exico, Mexico}
\email{lupercio@math.cinvestav.mx}
\subjclass[2020]{Primary 32S25, Secondary 32S35, 32S40}
\date{}
\keywords{isolated hypersurface singularity, spectrum, variance, vanishing cohomology, monodromy}
\begin{document}
\lefthyphenmin=2\relax\righthyphenmin=3\relax
\hyphenation{num-bers}
\emergencystretch=2em
\begin{abstract}
We construct a family of isolated threefold hypersurface singularities for which the variance of the spectrum exceeds one twelfth of its range, contrary to Hertling's conjecture. For the first member the excess is $1/1{,}009{,}008$, and its sign is determined by the line of constants on a transverse Milnor fibre with a free cyclic action of order thirteen.
\end{abstract}
\maketitle

How much of the spectrum of a singularity can one recover from its two ends?
Let $\alpha_1\leq\cdots\leq\alpha_\mu$ be the spectral numbers of an isolated
hypersurface singularity in $r$ variables, in the normalization in which
$\alpha_i+\alpha_{\mu+1-i}=r$. Hertling conjectured that
\[
 \Var(f):=\frac1\mu\sum_{i=1}^{\mu}\left(\alpha_i-\frac r2\right)^2
 \ \leq\ \frac{\alpha_\mu-\alpha_1}{12}.
\]
He proved equality for weighted homogeneous singularities~\cite{H}, and
Br\'elivet proved the inequality for plane curves~\cite{B}. In four variables
the variance can be larger.

Consider first the map $z\mapsto z^d$. The nearby fibre consists of $d$
points. A turn about the origin permutes them cyclically. The constant
functions extend across the origin, and the remaining $d-1$ characters give
the spectral numbers $1/d,2/d,\ldots,(d-1)/d$. In higher dimensions the
Hodge filtration on vanishing cohomology specifies the rational lifts of
the monodromy phases~\cite{S}.

\begin{mainthm}
The polynomial
\[
 F=x^7+y^7+xz^6+wy^5z+w^3x^3y+w^8
\]
has an isolated critical point at the origin of $\C^4$. Its Milnor number
is $1386$, its least and greatest spectral numbers are $4/7$ and $24/7$, and
\[
 \Var(F)=\frac5{21}+\frac1{1\,009\,008}.
\]
\end{mainthm}

The septic cone $H=F-w^8$ has a singular line. We chose its transverse
singularity so that the two ends of the Fermat spectrum survive the
perturbation. Hertling's equality then cancels the weighted homogeneous
terms in the variance, and one character of the transverse monodromy
decides the sign.

\begin{proof}
The projective surface $H=0$ has just one singular point, $P=[0:0:0:1]$.
Indeed, let $m_1,\dots,m_5$ be its monomials in the order displayed above.
At a singular point the four logarithmic derivatives of $H$ vanish, so the
vector of monomial values lies in the kernel of the exponent matrix (with
one column per monomial). Its kernel is spanned by $b=(-1,4,1,-6,2)$, which
also gives the relation $m_2^4m_3m_5^2=m_1m_4^6$.
If $m=cb$ with $c\ne0$, this relation and $\sum_i b_i=0$ give
$1=\prod_i b_i^{b_i}=-16/729$. Thus $m=0$, whence $x=y=0$ and
$H_x=z^6$ gives $z=0$.

In the chart $w=1$ the weighted principal part at $P$ is
\[
 g=x^3y+y^5z+xz^6,\qquad \deg(x,y,z)=(25,16,11),\qquad \deg g=91.
\]
The exponent determinant is $91$, so the logarithmic derivatives have no
common zero on the torus. On the coordinate planes the partial derivatives
vanish together only at the origin. Adding the higher-weight terms $x^7,y^7$
preserves the Milnor number, hence the spectrum~\cite{V}. The weighted
Jacobian algebra gives $\mu(g)=\prod_{h\in\{25,16,11\}}(91/h-1)=90$ and
least spectral number $(25+16+11)/91=4/7$~\cite{H}.

\pagebreak[3]
Write $F_k=H+w^{7+k}$ for $k\geq1$, so $F_1=F$. The spectrum formula for
this cone is stated for a general linear form $\ell$~\cite[Theorem~2.5]{Sa}.
Normalize $\ell(P)=1$ in the chart $w=1$ and put $\ell_s=(1-s)w+s\ell$.
Since $\ell_s(P)=1$, the Yomdin Milnor-number formula~\cite[p.~18]{ALM} gives an
isolated singularity $H+\ell_s^{7+k}$ with $\mu_k=6^4+90k$ for every $s$.
Its spectrum is constant~\cite{V}, so the formula applies to $w$ as well
\cite[Remark~3.9, especially (3.9.4)]{DS}.

For $F$ the formula starts with the spectrum of the Fermat septic
$x^7+y^7+z^7+w^7$ and, for each spectral number $a$ of $g$ counted with
multiplicity, replaces $L_7(a)$ by $L_8(a)$, where
\begin{equation}
 L_q(a)=\left\{a+\frac{j+\beta}{q}\;\middle|\; j=0,\ldots,q-1\right\},
 \qquad \beta=1-\{7a\}.
 \label{eq:packet}
\end{equation}
For $F_k$ the new progression is $L_{7+k}(a)$. Here $\{u\}$ denotes the
fractional part, so $\beta=1$ when $7a$ is integral. Indeed, the terms of
$L_7(a)$ are $(\lfloor7a\rfloor+j+1)/7$. Both progressions begin strictly
above $a\geq4/7$. The least Fermat spectral number $4/7$ therefore survives,
and symmetry gives $24/7$ at the other end. Write $W=20/7$ for their difference.

Put $B_2(u)=u^2-u+1/6$ and $S_q(a)=\sum_{t\in L_q(a)}(t-2)^2$. Summing the
arithmetic progressions in~\eqref{eq:packet} gives
\[
 S_{7+k}(a)-S_7(a)
 =k\left(\left(a-\tfrac32\right)^2+\tfrac1{12}\right)
 -\frac{k}{7(7+k)}B_2(\{7a\}).
\]
The Fermat spectrum has variance $W/12$. The spectrum of $g$ has centre
$3/2$ and width $3-2(4/7)=W-1$. By Hertling's equality its variance is
$(W-1)/12$, so the expression in parentheses sums to $90W/12$. It follows that
\begin{equation}
 \mu_k\left(\Var(F_k)-\frac W{12}\right)
 =-\frac{k}{7(7+k)}\sum_a B_2(\{7a\}).
 \label{eq:excess}
\end{equation}

The number thirteen comes from going once around the singular line of the
septic cone. Write $(x,y,z)=w(u,v,s)$. On the nearby level $H=\varepsilon$
the transverse equation is $H(u,v,s,1)=\varepsilon w^{-7}$. A turn of $w$
makes the transverse parameter turn seven times in the opposite direction.
On the weighted model $g$ these turns give $T^{-7}$, where $T$ is the
weighted monodromy of order $91$. Thus
$G=\langle T^{-7}\rangle=\langle T^7\rangle\cong\mu_{13}$.
Inverting the generator preserves the sum in~\eqref{eq:excess}
because $B_2(1-u)=B_2(u)$.

Let $M$ be the Milnor fibre of $g$. An element $\zeta\in G$ acts by
$(x,y,z)\mapsto(\zeta^{25}x,\zeta^{16}y,\zeta^{11}z)$. For a monomial $x^iy^jz^h$ in a homogeneous
basis of the Jacobian algebra, the associated form $x^iy^jz^h\,dx\wedge
dy\wedge dz$ has weight $d=25(i+1)+16(j+1)+11(h+1)$. Its spectral number
is $a=d/91$, and pullback by $\zeta$ multiplies it by $\zeta^d$.
Thus $\{7a\}=\{d/13\}$.

Each weight is prime to thirteen, so $G$ acts freely on $M$. The fibre is
homotopy equivalent to a bouquet of $90$ two-spheres~\cite[Theorems~6.5 and~7.2]{M}. Hence
$\chi(M)=91$ and $\chi(M/G)=7$.

Each cell downstairs lifts to a regular
$G$-orbit upstairs. Since the cohomology is concentrated in even degrees,
the equivariant Euler characteristic gives
\[
 H^0(M;\C)\oplus H^2(M;\C)\cong 7\,\C[G].
\]
Here we meet again the constant function. It spans $H^0(M;\C)$, and the
map from the constant sheaf to nearby cycles sends $1$ to this function.
Passing to vanishing cohomology removes its line. In $H^2(M;\C)$ this
leaves six copies of the trivial character and seven of every other character.

The thirteen characters of a regular representation together contribute
$\sum_{j=0}^{12}B_2(j/13)=1/78$. The trivial character alone contributes
$1/6$, more than all seven regular representations together. Removing it
leaves $7/78-1/6=-1/13$. For $k=1$, \eqref{eq:excess} now says that
the conjecture allows a total centred second moment of $330$, whereas
the spectrum of $F$ has $330+1/728$. Dividing by $1386$ proves the theorem.
\end{proof}

\begin{familycor}
For every integer $k\geq1$ the singularity $F_k=H+w^{7+k}$ has Milnor
number $1296+90k$, spectral endpoints $4/7$ and $24/7$, and
\[
 \Var(F_k)-\frac5{21}=\frac{k}{91(7+k)(1296+90k)}>0.
\]
\end{familycor}
\begin{proof}
Substitute $-1/13$ for the character sum in~\eqref{eq:excess}.
\end{proof}

Eriksson and Freixas i Montplet express the local BCOV coefficient in terms
of the spectral variance and a Bernoulli sum over the monodromy of the
isolated singularity~\cite[Theorem~2]{EF}. In~\eqref{eq:excess} the sum runs
over the seventh power of the transverse monodromy.

\begin{dimremark}
For a transverse curve with a free cyclic action the equivariant Euler
characteristic is $[H^0]-[H^1]$. On solving for the vanishing cohomology
$H^1$, the line of constants enters with a plus sign. For our transverse
surface it enters $H^2$ with a minus sign. Adjoining a square to $F$
translates its spectrum by $1/2$~\cite{S}, so the same excess occurs in
every hypersurface dimension at least three. Does Hertling's inequality
hold for isolated surface singularities in three variables?
\end{dimremark}

\section*{Acknowledgements}

{\raggedright Enrique Becerra thanks the Institute for the Mathematical Sciences of the
	Americas (IMSA) at the University of Miami for its hospitality, parts of this work were done while visiting IMSA. Ludmil Katzarkov acknowledges support from the Simons Foundation
(grant~\mbox{SFI-MPS-T-Institutes-00007697} and Simons Investigators
Award~\mbox{003136}), from the Ministry of Education and Science of
the Republic of Bulgaria (grant~\mbox{DO1-239/10.12.2024}), and from
the National Science Foundation (FRG grants~\mbox{DMS-2245099}
and~\mbox{DMS-2255039}). Ernesto Lupercio's work was supported by the Simons Foundation under grant \mbox{SFI-MPS-T-Institutes-00007697} and by the Ministry of Education and Science of
the Republic of Bulgaria under grant \mbox{DO1-239/10.12.2024}. He thanks Cinvestav
for sabbatical leave, during which most of this work was performed, and the
Institute for the Mathematical Sciences of the Americas (IMSA) at the
University of Miami for hospitality and support during the preparation of this
work. He thanks Mikhail Shkolnikov for helpful conversations.\par}

\section*{AI Declaration}
The mathematical ideas in this paper belong to the authors. Guided by the authors, OpenAI Codex (GPT-6) searched for the example, checked the proof, wrote the verification code, and assisted in revising the manuscript. Anthropic Claude (Fable 5.2) provided a separate computational and editorial review.

\end{document}